\documentclass[11pt,a4paper]{article}
\usepackage[T1]{fontenc}
\usepackage[utf8]{inputenc}
\usepackage{lmodern,amsmath,amssymb,amsthm,mathtools}
\usepackage[margin=20mm]{geometry}
\usepackage{microtype}
\usepackage{enumitem,xcolor,needspace,tikz}
\usepackage[labelfont=bf]{caption}
\usetikzlibrary{decorations.pathreplacing}
\usepackage[numbers,sort&compress]{natbib}
\usepackage[colorlinks=true,linkcolor=red!85!black,citecolor=blue!85!black,urlcolor=blue!85!black]{hyperref}
\hypersetup{pdftitle={Blowing up the P\'{o}sa--Seymour theorem}}
\usepackage{aliascnt}
\usepackage[noabbrev,capitalise]{cleveref}
\theoremstyle{plain}
\newtheorem{theorem}{Theorem}[section]
\newaliascnt{lemma}{theorem}
\newtheorem{lemma}[lemma]{Lemma}
\aliascntresetthe{lemma}
\newaliascnt{proposition}{theorem}
\newtheorem{proposition}[proposition]{Proposition}
\aliascntresetthe{proposition}
\newaliascnt{corollary}{theorem}

\aliascntresetthe{corollary}
\newaliascnt{conjecture}{theorem}
\newtheorem{conjecture}[conjecture]{Conjecture}
\aliascntresetthe{conjecture}
\newaliascnt{question}{theorem}
\newtheorem{question}[question]{Question}
\aliascntresetthe{question}
\theoremstyle{remark}
\newaliascnt{remark}{theorem}

\aliascntresetthe{remark}
\newtheoremstyle{claimstyle}{\medskipamount}{\medskipamount}
  {\normalfont}{}{\bfseries}{.}{.5em}{}
\theoremstyle{claimstyle}
\newaliascnt{claim}{theorem}
\newtheorem{claim}[claim]{Claim}
\aliascntresetthe{claim}
\crefname{theorem}{Theorem}{Theorems}
\crefname{lemma}{Lemma}{Lemmas}
\crefname{proposition}{Proposition}{Propositions}
\crefname{corollary}{Corollary}{Corollaries}
\crefname{conjecture}{Conjecture}{Conjectures}
\crefname{question}{Question}{Questions}
\crefname{remark}{Remark}{Remarks}
\crefname{claim}{Claim}{Claims}
\Crefname{claim}{Claim}{Claims}
\setlist{itemsep=2pt,topsep=4pt}
\allowdisplaybreaks[2]
\newcommand{\eps}{\varepsilon}
\newcommand{\N}{\mathbb N}
\newcommand{\floor}[1]{\left\lfloor #1\right\rfloor}
\begin{document}
\title{Blowing up the P\'{o}sa--Seymour theorem}
\author{Zhilan Wang\thanks{School of Mathematics, Shandong University, Jinan, Shandong 250100, China.
The authors are supported by National Natural Science Foundation of China (No.~12571373).
Emails: \texttt{202690000074@sdu.edu.cn} (Z.~Wang), \texttt{shuowei@mail.sdu.edu.cn} (S.~Wei).}
\and Shuo Wei\footnotemark[1]}
\date{}
\maketitle
\vspace{-3mm}
\begin{abstract}
\noindent
The P\'{o}sa--Seymour theorem states that every sufficiently large $n$-vertex graph with minimum degree at least $rn/(r+1)$ contains the $r$th power of a Hamilton cycle. Lang and Sanhueza-Matamala [\emph{Bull. Lond. Math. Soc.} \textbf{58} (2026)] proved a blow-up version of Dirac's theorem with clusters of order $\log n$, and conjectured an analogous extension to all powers of cycles. We prove a stronger form of this conjecture: for every integer $r\geq1$ and every $\eps,\eta>0$, there exist $c,M>0$ such that for every sufficiently large $n$-vertex graph $G$ with $\delta(G)\geq(r/(r+1)+\eps)n$ and every integer $\ell\in[n/(c\log n),n/M]$, the graph $G$ contains a vertex-spanning complete blow-up of the $r$th power of a cycle of length $\ell$ whose clusters all have size in $(1\pm\eta)n/\ell$. The logarithmic order of the cluster sizes is best possible, and the error term $\eps n$ cannot be replaced by $o(n)$.


\end{abstract}

\section{Introduction}\label{sec:intro}

Minimum degree conditions for Hamilton cycles and their powers form a classical theme in extremal graph theory.
Dirac~\cite{Dirac} proved that every graph $G$ on $n\geq3$ vertices with $\delta(G)\geq n/2$ contains a Hamilton cycle. P\'{o}sa conjectured an analogous condition $\delta(G)\geq2n/3$ for the square of a Hamilton cycle, and Seymour extended this to $\delta(G)\geq rn/(r+1)$ for the $r$th power of a Hamilton cycle. Koml\'{o}s, S\'{a}rk\"{o}zy, and Szemer\'{e}di proved an asymptotic version~\cite{KSS} as well as the exact P\'{o}sa--Seymour theorem~\cite{KSSsquare,KSSexact} for all sufficiently large graphs. Regularity-free proofs of P\'{o}sa's conjecture were later given in~\cite{CDK,LSS}.

A second classical direction concerns complete blow-ups of fixed graphs. For every graph $F$ with chromatic number $\chi(F)\geq2$, every $\eps>0$, and every positive integer $t$, the Erd\H{o}s--Stone theorem~\cite{ErdosStone} implies that every sufficiently large $n$-vertex graph $G$ satisfying $e(G)\geq (1-1/(\chi(F)-1)+\eps)\binom n2$ contains a complete blow-up of $F$ with $t$ vertices in each cluster. Quantitative refinements ask how large the clusters can be as $n$ grows.
Bollob\'{a}s and Erd\H{o}s~\cite{BollobasErdos} established the logarithmic scale for clique blow-ups. Nikiforov~\cite{Nikiforov} showed more generally that a positive density of copies of $F$ forces a complete blow-up of $F$ with clusters of order $\log n$, and Fox, Wigderson, and Zhou~\cite{FWZ} recently gave an iterative proof with improved bounds. These results motivate a spanning analogue for powers of cycles, with the edge-density assumption replaced by a minimum degree condition.

All graphs in this paper are finite and simple. For an integer $r\geq1$, the \textbf{$r$th power} $F^r$ of a graph $F$ is obtained from $F$ by joining all pairs of distinct vertices at distance at most $r$ in $F$. A \textbf{complete blow-up} of $F$ is obtained by replacing each vertex of $F$ with a nonempty cluster and each edge with a complete bipartite graph between the corresponding clusters.
A copy of such a blow-up in a graph $G$ is \textbf{vertex-spanning} (or simply \textbf{spanning}) if its clusters partition $V(G)$, the copy need not be induced.
Throughout, all logarithms are natural, and $(1\pm\eta)x$ denotes the interval $[(1-\eta)x,(1+\eta)x]$.

Lang and Sanhueza-Matamala proposed the following conjecture.

\begin{conjecture}[Lang and Sanhueza-Matamala~{\cite[Conjecture 1.2]{LSM}}]\label{conj}
For every integer $r\geq1$ and every $\eps,\eta>0$, there exist $c>0$ and $n_0$ such that every graph $G$ on $n\geq n_0$ vertices with
\begin{equation}\label{psdegree}
 \delta(G)\geq\left(\frac r{r+1}+\eps\right)n
\end{equation}
contains a vertex-spanning complete blow-up of the $r$th power of a cycle in which every cluster has size in $(1\pm\eta)c\log n$.
\end{conjecture}

\Needspace{9\baselineskip}
The same authors proved the case $r=1$.

\begin{theorem}[Lang and Sanhueza-Matamala~{\cite[Theorem 1.1]{LSM}}]\label{lang}
For every $\eps,\eta>0$, there exist $c>0$ and $n_0$ such that every graph $G$ on $n\geq n_0$ vertices with
$\delta(G)\geq(1/2+\eps)n$ contains a vertex-spanning complete blow-up of a cycle in which every cluster has size in
$(1\pm\eta)c\log n$.
\end{theorem}

We extend \cref{lang} to higher powers of cycles and resolve \cref{conj} in the following stronger form, allowing any cycle length from $n/(c\log n)$ to $n/M$.

\Needspace{5\baselineskip}
\begin{theorem}\label{main}
For every integer $r\geq1$ and every $\eps,\eta>0$, there exist $c, M>0$ and $n_0$ such that the following holds for every graph $G$ on $n\geq n_0$ vertices with $\delta(G)\geq(r/(r+1)+\eps)n$. For every integer $\ell\in[n/(c\log n),n/M]$, the graph $G$ contains a vertex-spanning complete blow-up of the $r$th power of a cycle of length $\ell$ in which every cluster has size in $(1\pm\eta)n/\ell$.
\end{theorem}

The Bandwidth Theorem of B\"{o}ttcher, Schacht, and Taraz~\cite{BST} states that \eqref{psdegree} guarantees every $n$-vertex $(r+1)$-colorable graph of bounded maximum degree and sublinear bandwidth, which in particular yields spanning blow-ups of powers of cycles with bounded cluster sizes. See also~\cite{BTW} for an extension to graphs of bounded arrangeability. When applied to graphs, the hypergraph bandwidth theorem of Lang and Sanhueza-Matamala~\cite{LSMbandwidth} shows that \eqref{psdegree} guarantees every given spanning blow-up of the $r$th power of a cycle with cluster sizes at most $(\log\log n)^a$ for a suitable constant $a>0$. At the same threshold, \cref{main} produces a spanning blow-up with nearly equal clusters of order $\log n$.

The logarithmic order is best possible. Indeed, for $0<\eps<1/(r+1)$, fix $p$ with $r/(r+1)+\eps<p<1$. With high probability, $G(n,p)$ satisfies \eqref{psdegree} and contains no $K_{t,t}$ for $t=\lceil C\log n\rceil$, where $C=C(p)$ is sufficiently large. Since consecutive clusters in a blow-up span a complete bipartite graph, superlogarithmic cluster sizes cannot be guaranteed.

Moreover, the error term $\eps n$ in \eqref{psdegree} cannot be replaced by $o(n)$, even if the clusters are not required to have nearly equal sizes.

\begin{proposition}\label{example}
Let $r\geq1$ be an integer, and let $\xi=\xi(n)$ satisfy $\xi\geq(\log n)/n$ and $\xi\to0$ as $n\to\infty$.
There exist $C=C(r)>0$ and $n_0$ such that for every $n\geq n_0$ there is an $n$-vertex graph $G_n$ with $\delta(G_n)\geq(r/(r+1)+\xi)n$ in which every spanning complete blow-up of the $r$th power of a cycle on $\ell\geq\max\{3,r+1\}$ vertices has a cluster of size at most $C\log n/\log(1/\xi)$.
\end{proposition}

In particular, an $o(n)$ error term cannot guarantee clusters of order $\log n$, and an error term of $n^{1-\alpha}$ for fixed $0<\alpha<1$ cannot even guarantee unbounded cluster sizes.

\paragraph{Proof strategy and organization.}
Following the framework of Lang and Sanhueza-Matamala~\cite{LSM}, we partition the vertex set into $K_{r+1}$-blow-ups with clusters of order $\log n$, connect them cyclically, and balance the cluster sizes. Rather than building the cover via lower-regular hypergraph tilings and degree inheritance as in~\cite{LSM}, we avoid regularity methods and the P\'{o}sa--Seymour theorem altogether by combining an elementary iterative covering argument with an inductive clique-chain connector.

After setting up the notation and proving \cref{example} in Section~\ref{sec:pre}, we construct the spanning $K_{r+1}$-blow-up partition with cluster sizes differing by at most one in Section~\ref{sec:cover} by repeatedly repartitioning a blow-up together with uncovered vertices into smaller blow-ups. In Section~\ref{sec:connect}, we connect any two such $K_{r+1}$-blow-ups by an ordered blow-up of the $r$th power of a path with exact control over its length modulo $r+1$.
Finally, in Section~\ref{sec:assembly}, we join consecutive $K_{r+1}$-blow-ups cyclically and split each remaining cluster into nearly equal blocks to obtain the desired cycle length $\ell$, completing the proof of \cref{main}.

\section{Preliminaries and sharpness}\label{sec:pre}

\subsection{Notation}\label{subsec21}
For a graph $G$, write $N_G(x)$ for the neighborhood of $x$ and $d_G(x,U)=|N_G(x)\cap U|$. We omit the subscript when the graph is clear. For disjoint nonempty sets $U,W\subseteq V(G)$, we say that $U$ is \textbf{complete} to $W$ if every vertex of $U$ is adjacent to every vertex of $W$. We write $\N=\{1,2,\ldots\}$ and $[k]=\{1,\ldots,k\}$ for $k\in\N$, and call a set of size $s$ an \textbf{$s$-set}. A \textbf{labeled copy} of a graph $F$ in $G$ is an injective edge-preserving map from $V(F)$ to $V(G)$.

For a graph $R$, we call a complete blow-up of $R$ an \textbf{$R$-blow-up}. Write $P_\ell$ and $C_\ell$ for the path and cycle on $\ell$ vertices, respectively. A $P_\ell^r$-blow-up in $G$ consists of pairwise disjoint nonempty subsets $V_1,\ldots,V_\ell\subseteq V(G)$ such that $V_i$ is complete to $V_j$ whenever $1\leq|i-j|\leq r$.

A blow-up is \textbf{$M$-balanced} if every cluster has size $M$. Write $K_k(M)$ for the $M$-balanced complete blow-up of $K_k$. A \textbf{$K_k(M)$-tiling} in $G$ is a family of pairwise vertex-disjoint copies of $K_k(M)$ in $G$, whose elements are called \textbf{tiles}.

For $a,b\in(0,1]$, we write $a\ll b$ to mean that there is a non-decreasing function $f:(0,1]\to(0,1]$ such that the subsequent statement holds whenever $a\leq f(b)$. Hierarchies with more constants are defined analogously and are read from right to left. Implicit constants in asymptotic notation may depend on the fixed parameters. Note that whenever an $n$-vertex graph $G$ satisfies $\delta(G)\geq(1-1/k+\eps)n$ with $k\geq2$ and $\eps>0$, we automatically have $\eps<1/k$, since $\delta(G)<n$.

\subsection{Auxiliary results}\label{subsec22}
We use the following consequence of Nikiforov's theorem to find clique blow-ups with clusters of order $\log n$.

\begin{lemma}[Nikiforov~{\cite[Theorem 1]{Nikiforov}}]\label{nikiforov}
For every integer $k\geq2$ and every $\beta>0$, there exist $a>0$ and $n_0$ such that every graph on $n\geq n_0$ vertices containing at least $\beta n^k$ labeled copies of $K_k$ contains a $K_k$-blow-up whose clusters all have size at least $a\log n$.
\end{lemma}

We use the following common-neighborhood lemma in both the tiling and the connecting arguments. Its proof extends the two-set argument of Lang and Sanhueza-Matamala~\cite{LSM}.

\begin{lemma}\label{common-nbr}
Let $s,t,M\in\N$ and $0<\alpha<1$. Let $G$ be a graph, let $U_1,\ldots,U_t\subseteq V(G)$ be pairwise disjoint sets of size $M$, and let $W\subseteq V(G)$ satisfy $d(w,U_j)\geq\alpha M$ for all $w\in W$ and $j\in[t]$. If $s\leq\alpha M/2$ and $|W|(\alpha/2)^{st}\geq s$, then there exist $s$-sets $U'_j\subseteq U_j$ for $j\in[t]$ and an $s$-set $W'\subseteq W$ such that $W'$ is disjoint from and complete to every $U'_j$.
\end{lemma}

\begin{proof}
For each $j\in[t]$, independently choose an $s$-set $U'_j\subseteq U_j$ uniformly at random, and let $Z$ be the number of common neighbors of $U'_1\cup\cdots\cup U'_t$ in $W$. For every $w\in W$ and $j\in[t]$, since $d(w,U_j)\geq\alpha M$ and $s\leq\alpha M/2$, each factor $(d(w,U_j)-i)/(M-i)$ with $0\leq i<s$ is at least $(\alpha M-s)/M\geq\alpha/2$, and hence $\binom{d(w,U_j)}{s}/\binom{M}{s}\geq(\alpha/2)^s$. It follows that
\[
 \mathbb E Z
 =\sum_{w\in W}\prod_{j=1}^t\left(\binom{d(w,U_j)}{s}\Big/\binom{M}{s}\right)
 \geq |W|\left(\frac{\alpha}{2}\right)^{st}\geq s.
\]
Thus some choice of $U'_1,\ldots,U'_t$ has at least $s$ common neighbors in $W$. Let $W'$ consist of any $s$ of them, $W'$ is disjoint from every $U'_j$.
\end{proof}

\subsection{Sharpness of Theorem~\ref{main}}\label{subsec23}
\begin{proof}[Proof of \cref{example}]
For sufficiently large $n$, set $m=\floor{n/(r+1)}$ and partition an $n$-vertex set into $V_0,\ldots,V_r$, each of size $m$ or $m+1$. Let $B$ be the graph obtained by making $V_0$ and $V_1$ cliques and adding all edges between distinct parts except between $V_0$ and $V_1$. Write $p=32(r+1)\xi$, so that $0<p<1/2$. Let $H$ be the random graph obtained by including each non-edge of $B$ independently with probability $p$, and set $s=\lceil4\log n/\log(1/p)\rceil$.
Since $m-1\geq n/(2(r+1))$, we have $p(m-1)/8\geq 2\xi n\geq 2\log n$.
Every vertex has at least $m-1$ non-neighbors in $B$, so a Chernoff bound and a union bound give
\[
 \mathbb P\left(\delta(H)<\frac{p(m-1)}{2}\right)
 \leq n\exp\left(-\frac{p(m-1)}{8}\right)
 \leq n^{-1}=o(1).
\]
The expected number of copies of $K_{s,s}$ in $H$ is at most $n^{2s}p^{s^2}\leq n^{-2s}$.
Thus we may choose $H$ with $\delta(H)\geq p(m-1)/2$ and no $K_{s,s}$.
Since $\delta(B)\geq rn/(r+1)-2$ and $p(m-1)/2\geq 8\xi n$, the graph $G_n=B\cup H$ satisfies
\[
 \delta(G_n)\geq\frac{r}{r+1}n-2+\frac{p(m-1)}{2}
 \geq\left(\frac{r}{r+1}+\xi\right)n.
\]

Suppose for a contradiction that $G_n$ contains a spanning $C_\ell^r$-blow-up with $\ell\geq\max\{3,r+1\}$ whose clusters $X_1,\ldots,X_\ell$ in cyclic order all have size at least $2(r+1)s$.
Then $2(r+1)\ell s\leq\sum_{i=1}^\ell|X_i|=n$, so $\ell s\leq n/(2(r+1))<m$.
Call an index $i\in[\ell]$ \textbf{$j$-heavy} if $|X_i\cap V_j|\geq s$.
Since $|X_i|\geq 2(r+1)s>(r+1)(s-1)$, every index is $j$-heavy for some $j\in\{0,\ldots,r\}$.
Moreover, both $0$-heavy and $1$-heavy indices exist: otherwise $|V_j|<\ell s<m$ for some $j\in\{0,1\}$, contradicting $|V_j|\geq m$.

Because $B$ has no edges within $V_j$ for $j\geq2$ or between $V_0$ and $V_1$, while $H$ contains no $K_{s,s}$, any two distinct $j$-heavy indices with $j\geq2$ have cyclic distance at least $r+1$, and the same holds for a $0$-heavy index and a distinct $1$-heavy index.
If some index is both $0$-heavy and $1$-heavy, then the $r$ indices following it in cyclic order are distinct from it and from one another since $\ell\geq r+1$, and none of them has either property.
Otherwise, choose a $0$-heavy index and a $1$-heavy index at minimum cyclic distance.
Their distance is at least $r+1$, and on a shortest arc between them all interior indices have neither property, since any such index of either type would give a closer pair.
Hence in either case there are $r$ consecutive indices that are neither $0$-heavy nor $1$-heavy.

Each of these $r$ indices must therefore be $j$-heavy for some $j\in\{2,\ldots,r\}$, which is already impossible when $r=1$. Each such $j$ can occur at most once, since these indices have pairwise cyclic distances at most $r-1$. This is a contradiction, as there are only $r-1$ available values of $j$.
Thus every spanning $C_\ell^r$-blow-up in $G_n$ with $\ell\geq\max\{3,r+1\}$ contains a cluster of size less than $2(r+1)s$. Since $\log(1/p)\geq\log(1/\xi)/2$ and $\log(1/\xi)<\log n$, we have $2(r+1)s\leq 20(r+1)\log n/\log(1/\xi)$, completing the proof with $C=20(r+1)$.
\end{proof}

\section{Spanning clique blow-up tilings}\label{sec:cover}

The Hajnal--Szemer\'{e}di theorem~\cite{HS} yields a spanning $K_k$-tiling in every $n$-vertex graph with $k\mid n$ and minimum degree at least $(1-1/k)n$. The theorem of Alon and Yuster~\cite{AlonYuster} extends this to $m$-balanced $K_k$-blow-ups for any fixed $m$ and $\eps>0$ in every sufficiently large $n$-vertex graph with $km\mid n$ and minimum degree at least $(1-1/k+\eps)n$. The following theorem allows $m$ to grow logarithmically with $n$ and removes the divisibility condition by letting some clusters have size $m+1$. In the proof of \cref{main}, we apply it with $k=r+1$ to obtain the initial partition of $V(G)$ into $K_{r+1}$-blow-ups.

\begin{theorem}\label{covering}
For every integer $k\geq2$ and every $\eps>0$, there exist $c_0>0$ and $n_0$ such that every $n$-vertex graph $G$ with $n\geq n_0$ and $\delta(G)\geq(1-1/k+\eps)n$ has the following property. For every integer $1\leq m\leq c_0\log n$, there is a partition of $V(G)$ into $K_k$-blow-ups whose clusters all have size $m$ or $m+1$. Moreover, all but fewer than $n^{1/2}$ of the blow-ups are $m$-balanced, and each remaining blow-up has precisely one cluster of size $m+1$.
\end{theorem}

The proof proceeds in two stages. Adapting the iterative logarithmic cover strategy of DeBiasio, Faizullah, and Khan~\cite{DFK} to general $k$, we first obtain an almost spanning tiling by repeatedly reducing the cluster size and augmenting the tiling. We then incorporate the remaining vertices without uncovering any previously covered vertex.

Throughout this section, fix an integer $k\geq2$ and $\eps>0$, choose an integer $D$ and $a>0$ with $a\ll 1/D\ll\eps,1/k$, write $\alpha=\eps/4$, and assume that $n$ is sufficiently large.

\subsection{Augmenting a tiling}\label{subsec31}
As in~\cite{DFK} for $k=3$, we incorporate uncovered vertices into a $K_k(m)$-tiling by finding a copy of $K_{k+1}(km)$ and repartitioning it into $k+1$ copies of $K_k(m)$.

\begin{lemma}\label{augment}
Let $M=Dm\leq a\log n$ for some $m\in\N$, and let $T$ be a copy of $K_k(M)$ in an $n$-vertex graph $G$, with clusters $U_1,\ldots,U_k$. Suppose that $W\subseteq V(G)\setminus V(T)$ satisfies $|W|\geq n^{1/3}$ and $d(w,U_j)\geq\alpha M$ for all $w\in W$ and $j\in[k]$. Then there exists a set $W'\subseteq W$ of size $km$ such that $G[V(T)\cup W']$ contains a spanning $K_k(m)$-tiling.
\end{lemma}

\begin{proof}
Let $s=km$. Since $s\leq \alpha M/2\leq a\log n$ and $|W|\geq n^{1/3}$, we have
\[
 |W|(\alpha/2)^{sk}
 \geq n^{1/3}(\alpha/2)^{ak\log n}= n^{1/3-ak\log(2/\alpha)}
 \geq n^{1/6}\geq s.
\]
By \cref{common-nbr}, there exist $s$-sets $A_j\subseteq U_j$ for $j\in[k]$ and an $s$-set $A_0\subseteq W$ complete to each $A_j$. Since $W\subseteq V(G)\setminus V(T)$, the sets $A_0,\ldots,A_k$ form a copy of $K_{k+1}(km)$.

We repartition these $k+1$ clusters into $k+1$ tiles, omitting a different cluster from each tile. For each $j\in\{0,\ldots,k\}$, partition $A_j$ into $m$-sets $A_{j,i}$ for $i\in\{0,\ldots,k\}\setminus\{j\}$. For each $i\in\{0,\ldots,k\}$, the sets $A_{j,i}$ with $j\neq i$ form a copy of $K_k(m)$. These $k+1$ copies partition $A_0\cup\cdots\cup A_k$. Moreover, each set $U_j\setminus A_j$ with $j\in[k]$ has size $(D-k)m$, so their union can be partitioned into $D-k$ further copies of $K_k(m)$. Taking $W'=A_0$, the resulting $D+1$ copies partition $V(T)\cup W'$, as required.
\end{proof}

We next count the tiles that can be used to incorporate an uncovered vertex. Let $G$ be an $n$-vertex graph with $\delta(G)\geq(1-1/k+\eps)n$, and let $\mathcal T$ be a $K_k(M)$-tiling in $G$ with uncovered set $X$. For $x\in X$ and $T\in\mathcal T$, call $(x,T)$ \textbf{good} if $x$ has at least $\alpha M$ neighbors in each cluster of $T$. Suppose that $x\in X$ satisfies $d(x,X)\leq(1-1/k)|X|+\eps n/4$, and let $g$ be the number of tiles $T\in\mathcal T$ for which $(x,T)$ is good. Every other tile in $\mathcal T$ has a cluster containing at least $(1-\alpha)M$ non-neighbors of $x$. Since the tiles of $\mathcal T$ are vertex-disjoint and lie outside $X$, we have
\[
 (|\mathcal T|-g)(1-\alpha)M
 \leq n-d(x)-(|X|-d(x,X))
 \leq(1/k-\eps)n-|X|+d(x,X).
\]
Since $|\mathcal T|kM=n-|X|$ implies $\alpha|\mathcal T|M\leq\alpha n/k\leq\eps n/8$, rearranging and using $d(x,X)\leq(1-1/k)|X|+\eps n/4$ gives
\[
 gM\geq(1-\alpha)gM\geq\eps n+(1-1/k)|X|-d(x,X)-\alpha|\mathcal T|M\geq\frac{\eps n}{2}.
\]
Thus $x$ forms a good pair with at least $\eps n/(2M)$ tiles in $\mathcal T$.

\subsection{Almost spanning tilings}\label{subsec32}

\begin{lemma}\label{ac-lemma}
For every $\gamma>0$, there exist $c_1>0$ and $n_0$ such that every $n$-vertex graph $G$ with $n\geq n_0$ and $\delta(G)\geq(1-1/k+\eps)n$ contains a $K_k(m)$-tiling covering all but at most $\gamma n$ vertices for every integer $1\leq m\leq c_1\log n$.
\end{lemma}

\begin{proof}
We may assume $0<\gamma\leq\eps$. Choose an integer $\ell>8D/\gamma$ and write $c_1=aD^{-\ell}$. Given an integer $1\leq m\leq c_1\log n$, define $M_i=D^{\ell-i}m$ for $0\leq i\leq\ell$, so that $M_0\leq a\log n$ and $M_\ell=m$. The tiling is built in at most $\ell$ rounds along the sizes $M_0,\ldots,M_\ell$, augmenting a maximal $K_k(M_i)$-tiling whenever more than $\gamma n$ vertices remain uncovered. To carry out one round, we first find many vertices of low internal degree in the uncovered set.

\begin{claim}\label{degree-cl}
Let $X\subseteq V(G)$ satisfy $|X|\geq\gamma n$, and let $1\leq M\leq a\log n$ be an integer. If $G[X]$ contains no copy of $K_k(M)$, then at least $|X|/(2k)$ vertices $x\in X$ satisfy $d(x,X)<(1-1/k)|X|$.
\end{claim}

\begin{proof}
\renewcommand*{\qedsymbol}{$\blacksquare$}
Suppose otherwise, and set $Y=\{x\in X:d(x,X)\geq(1-1/k)|X|\}$. Then $|Y|>(1-1/(2k))|X|$, so for every $S\subseteq Y$ with $|S|\leq k-1$, we have
\[
 \Bigl|Y\cap\bigcap_{y\in S}N(y)\Bigr|
 \geq |Y|-\sum_{y\in S}(|X|-d(y,X))
 >\left(1-\frac1{2k}-\frac{k-1}{k}\right)|X|
 =\frac{|X|}{2k}.
\]
Thus, by successively choosing the vertices of a clique in $Y$, we obtain at least $(|X|/(2k))^k$ labeled copies of $K_k$ in $G[X]$. Since $|X|\geq\gamma n$, $M\leq a\log n$, and $a\ll 1/k$, applying \cref{nikiforov} to $G[X]$ with $\beta=(2k)^{-k}$ yields a $K_k$-blow-up with clusters of size at least $2a\log|X|\geq a\log n\geq M$, a contradiction.
\end{proof}
The next claim uses \cref{degree-cl} to augment the tiling by reducing the cluster size.

\begin{claim}\label{augment-tiling}
Let $M=Dm'\leq a\log n$ for some $m'\in\N$, and let $\mathcal T$ be a $K_k(M)$-tiling in $G$ whose uncovered set $X$ has size at least $\gamma n$. If $G[X]$ contains no copy of $K_k(M)$, then $G$ contains a $K_k(m')$-tiling covering all vertices covered by $\mathcal T$ and at least $\gamma n/(8D)$ additional vertices.
\end{claim}

\begin{proof}
\renewcommand*{\qedsymbol}{$\blacksquare$}
Let $X_0=\{x\in X:d(x,X)<(1-1/k)|X|\}$. By \cref{degree-cl}, $|X_0|\geq\gamma n/(2k)$. As shown in Section~\ref{subsec31}, every $x\in X_0$ forms a good pair with at least $\eps n/(2M)$ tiles in $\mathcal T$.

Set $h=\floor{\gamma n/(4kM)}$. We apply \cref{augment} successively to $h$ distinct tiles in $\mathcal T$, using $km'$ previously uncovered vertices of $X_0$ at each step. After $j<h$ applications, let $W$ be the set of vertices of $X_0$ not yet covered. Since $km'\leq M$, we have $|W|\geq|X_0|-jkm'\geq\gamma n/(2k)-hM\geq\gamma n/(4k)$. Moreover, $h\leq\gamma n/(4kM)\leq\eps n/(8M)$, so each vertex of $W$ forms a good pair with at least $\eps n/(2M)-h\geq\eps n/(4M)$ unused tiles in $\mathcal T$. Double counting these good pairs using $|\mathcal T|\leq n/(kM)$ yields an unused tile $T\in\mathcal T$ and a set $W'\subseteq W$ of size at least $(\eps k/4)|W|\geq(\eps\gamma/16)n$ such that $(w,T)$ is good for every $w\in W'$. As $|W'|\geq n^{1/3}$, \cref{augment} partitions $V(T)$ together with $km'$ vertices of $W'$ into $D+1$ copies of $K_k(m')$. Hence all $h$ applications are possible.

Partition each unused tile in $\mathcal T$ into $D$ copies of $K_k(m')$. The resulting tiling covers all vertices covered by $\mathcal T$ and $hkm'\geq\gamma n/(8D)$ additional vertices, since $h\geq\gamma n/(8kM)$ and $M=Dm'$.
\end{proof}

Starting from the empty $K_k(M_0)$-tiling, we iterate for $i=0,\ldots,\ell-1$ as follows. Extend the current $K_k(M_i)$-tiling to a maximal one by adding copies of $K_k(M_i)$ in its uncovered set. If at most $\gamma n$ vertices remain uncovered, partition each tile into $D^{\ell-i}$ copies of $K_k(m)$ to obtain the desired tiling and stop. Otherwise, \cref{augment-tiling} gives a $K_k(M_{i+1})$-tiling covering all previously covered vertices and at least $\gamma n/(8D)$ additional vertices. Since $\ell\gamma/(8D)>1$, the process must stop for some $i<\ell$, yielding the desired $K_k(m)$-tiling.
\end{proof}

\subsection{Completing the tiling}\label{subsec33}

\begin{proof}[Proof of \cref{covering}]
Choose $0<\gamma\ll 1/D,\eps$, let $c_1>0$ be given by \cref{ac-lemma}, and write $c_0=\min\{c_1,a\}/D$. Given an integer $1\leq m\leq c_0\log n$, let $M=Dm$. By \cref{ac-lemma}, $G$ contains a $K_k(M)$-tiling $\mathcal T$ leaving a set $X_0$ of at most $\gamma n$ uncovered vertices. Every $x\in X_0$ satisfies $d(x,X_0)\leq|X_0|\leq\eps n/4\leq(1-1/k)|X_0|+\eps n/4$, and hence by Section~\ref{subsec31} forms a good pair with at least $\eps n/(2M)$ tiles in $\mathcal T$.

We cover $X_0$ in two stages, using a distinct tile in $\mathcal T$ at each step. Let $X$ denote the set of remaining uncovered vertices, starting with $X=X_0$. In the first stage, each step covers $km$ vertices of $X$ while $|X|\geq n^{1/2}$. In the second stage, each step covers one vertex of $X$ once $|X|<n^{1/2}$. Throughout both stages, the number of tiles in $\mathcal T$ used is at most
\[
 \frac{|X_0|}{km}+n^{1/2}\leq\frac{\gamma Dn}{kM}+n^{1/2}\leq\frac{\eps n}{8M}.
\]
Hence each vertex of $X$ forms a good pair with at least $\eps n/(4M)$ unused tiles in $\mathcal T$.

In the first stage, while $|X|\geq n^{1/2}$, double counting good pairs between $X$ and the unused tiles in $\mathcal T$ using $|\mathcal T|\leq n/(kM)$ gives an unused tile $T\in\mathcal T$ and a set $W\subseteq X$ of size at least $(\eps k/4)|X|\geq(\eps/4)n^{1/2}$ such that $(w,T)$ is good for every $w\in W$. Since $|W|\geq n^{1/3}$, by \cref{augment} we can partition $V(T)$ together with $km$ vertices of $W$ into $D+1$ copies of $K_k(m)$. Remove these $km$ vertices from $X$ and mark $T$ as used.

In the second stage, while $X\neq\emptyset$, pick $x\in X$ and choose an unused tile $T\in\mathcal T$ for which $(x,T)$ is good, with clusters $U_1,\ldots,U_k$. Since $\alpha M=(\eps D/4)m\geq m$, there exist $m$-sets $A_j\subseteq U_j\cap N(x)$ for all $j\in[k]$. Then $A_1\cup\{x\},A_2,\ldots,A_k$ form a $K_k$-blow-up with precisely one cluster of size $m+1$, and the union of the sets $U_j\setminus A_j$ for $j\in[k]$ can be partitioned into $D-1$ copies of $K_k(m)$. Remove $x$ from $X$ and mark $T$ as used.

Finally, partition each unused tile in $\mathcal T$ into $D$ copies of $K_k(m)$. The resulting $K_k$-blow-ups partition $V(G)$. All of them are $m$-balanced except for one blow-up per vertex covered in the second stage, each of which has precisely one cluster of size $m+1$. Since fewer than $n^{1/2}$ vertices are covered in the second stage, this proves \cref{covering}.
\end{proof}

\section{Connecting clique blow-ups}\label{sec:connect}

We now construct ordered connectors between clique blow-ups with clusters of order $\log n$. The main observation is that above the minimum degree threshold $(1-1/k)n$, any family of at most $k$ vertex sets of size of order $\log n$ has a common neighborhood of order $\log n$ after shrinking the sets. We use this to build a bounded-length chain of overlapping clique blow-ups and reorder its last $k$ clusters, following the connecting and cyclic replacement ideas of Koml\'{o}s, S\'{a}rk\"{o}zy, and Szemer\'{e}di~\cite{KSS}.

\begin{lemma}\label{extension}
Let $k\geq2$ be an integer and $1/n\ll a\ll\eps,1/k$. Let $G$ be an $n$-vertex graph with $\delta(G)\geq(1-1/k+\eps)n$, and let $U_1,\ldots,U_t\subseteq V(G)$ be pairwise disjoint $M$-sets, where $1\leq t\leq k$ and $M\leq a\log n$. Let $F\subseteq V(G)$ satisfy $|F|\leq\eps n/4$. Then for every integer $1\leq m\leq\eps M/4$, there are $m$-sets $U'_j\subseteq U_j$ for $j\in[t]$ and an $m$-set $W\subseteq V(G)\setminus F$ such that $W$ is disjoint from and complete to every $U'_j$.
\end{lemma}

\begin{proof}
For each $j\in[t]$, set $P_j=\{v\in V(G):d(v,U_j)\geq\eps M/2\}$. Double counting gives
\[
 M\delta(G)\leq\sum_{v\in V(G)}d(v,U_j)\leq M(|P_j|+\eps n/2),
\]
so $|P_j|\geq(1-1/k+\eps/2)n$. Since $t\leq k$ and $1/k-\eps/2>0$, the set $W_0=\bigl(\bigcap_{j=1}^t P_j\bigr)\setminus F$ satisfies $|W_0|\geq n-t(1/k-\eps/2)n-\eps n/4\geq\eps n/2$. Moreover, since $tm\leq ka\log n$,
\[
 |W_0|(\eps/4)^{tm}
 \geq(\eps/2)n(\eps/4)^{ak\log n}
 =(\eps/2)n^{1-ak\log(4/\eps)}
 \geq(\eps/2)n^{1/2}\geq m.
\]
Applying \cref{common-nbr} to $W_0$ with $\alpha=\eps/2$ and $s=m$ yields the required sets.
\end{proof}

In the proof of \cref{main}, we apply the following proposition iteratively with $k=r+1$ to join consecutive $K_{r+1}$-blow-ups from \cref{covering} cyclically and match the desired cycle length modulo $r+1$.

\begin{proposition}\label{connector}
For every integer $k\geq2$ and all $\eps,a>0$, there exist $b>0$ and an integer $L=L(k)\geq 2k+1$ such that the following holds for all sufficiently large $n$. Let $G$ be an $n$-vertex graph with $\delta(G)\geq(1-1/k+\eps)n$, and let $(A_1,\ldots,A_k)$ and $(B_1,\ldots,B_k)$ be two vertex-disjoint $K_k$-blow-ups in $G$ whose clusters all have size at least $\floor{a\log n}$.
Then for every integer $1\leq m\leq b\log n$ and every integer $L\leq\ell<L+k$, $G$ contains an $m$-balanced $P_\ell^{k-1}$-blow-up whose first $k$ clusters lie in $A_1,\ldots,A_k$ in this order and whose last $k$ clusters lie in $B_1,\ldots,B_k$ in this order.
\end{proposition}

\begin{proof}
By decreasing $a$ if necessary, we may assume $a\ll\eps,1/k$. Write $D=\lceil4/\eps\rceil$, $L_0=k+k3^{k-1}+3k(k-1)$, $L=L_0+k(k-1)$, and $b=a/((L+k)D^{L_0})$. Given an integer $1\leq m\leq b\log n$, define $M_i=D^{L_0-i}(L+k)m$ for $0\leq i\leq L_0$, so that $M_0\leq a\log n$, $M_{L_0}=(L+k)m$, and $M_{i+1}\leq\eps M_i/4$ for each $i<L_0$.

Throughout the proof we maintain a collection of pairwise disjoint classes, initially consisting of $M_0$-sets $A'_j\subseteq A_j$ and $B'_j\subseteq B_j$ for $j\in[k]$. After $i$ applications of \cref{extension}, every class in the collection has size $M_i$. At the next step, we apply \cref{extension} with $M_{i+1}$ in place of $m$ to at most $k$ chosen classes from the collection, taking $F$ to be the union of all classes currently in the collection. Keeping the same names, we replace the chosen classes by the $M_{i+1}$-subsets returned by the lemma, shrink every other class in the collection to an $M_{i+1}$-subset, and add the new $M_{i+1}$-set to the collection. Replacing classes by subsets preserves all complete pairs already established, and as long as at most $L_0$ applications are made, $|F|\leq(2k+L_0)a\log n\leq\eps n/4$, so each new class is disjoint from all previous ones. We next construct the connector using at most $L_0$ applications, starting with a short chain between $\{A'_1,\ldots,A'_k\}$ and $\{B'_1,\ldots,B'_k\}$.

\begin{claim}\label{chain}
Let $\mathcal K$ and $\mathcal K'$ be two families of $k$ pairwise complete classes in the collection, and let $\mathcal S\subseteq\mathcal K\cap\mathcal K'$ satisfy $|\mathcal S|<k$. Set $d=k-|\mathcal S|$. There exists a sequence $\mathcal K=\mathcal K_0,\ldots,\mathcal K_T=\mathcal K'$ of families of $k$ pairwise complete classes, each containing $\mathcal S$, such that consecutive families differ in exactly one class, $T\leq3^{d-1}$, and at most $k(3^{d-1}-1)$ new classes are introduced.
\end{claim}

\begin{proof}
\renewcommand*{\qedsymbol}{$\blacksquare$}
We proceed by induction on $d$. If $\mathcal K=\mathcal K'$, we take $T=0$, and if $d=1$ and $\mathcal K\neq\mathcal K'$, we take $T=1$. Suppose now that $d\geq2$. Since $|\mathcal K\setminus\mathcal S|=|\mathcal K'\setminus\mathcal S|=d\geq2$, we may choose distinct classes $A\in\mathcal K\setminus\mathcal S$ and $B\in\mathcal K'\setminus\mathcal S$. Since $|\mathcal S\cup\{A,B\}|\leq k$, \cref{extension} supplies a new class $W$ complete to each class in $\mathcal S\cup\{A,B\}$.
Both $\mathcal S\cup\{A,W\}$ and $\mathcal S\cup\{B,W\}$ are families of $k-d+2$ pairwise complete classes. By $2(d-2)$ further applications of \cref{extension}, extend them to families $\mathcal C$ and $\mathcal D$ of $k$ pairwise complete classes, respectively. 

Now $\mathcal K\cap\mathcal C\supseteq\mathcal S\cup\{A\}$, $\mathcal C\cap\mathcal D\supseteq\mathcal S\cup\{W\}$, and $\mathcal D\cap\mathcal K'\supseteq\mathcal S\cup\{B\}$, each of size $|\mathcal S|+1$. Applying the induction hypothesis successively to $(\mathcal K,\mathcal C)$, $(\mathcal C,\mathcal D)$, and $(\mathcal D,\mathcal K')$ with these common subfamilies gives three sequences: from $\mathcal K$ to $\mathcal C$, from $\mathcal C$ to $\mathcal D$, and from $\mathcal D$ to $\mathcal K'$. Every family in these sequences contains $\mathcal S$, and each sequence takes at most $3^{d-2}$ steps and introduces at most $k(3^{d-2}-1)$ new classes. Joining them at $\mathcal C$ and $\mathcal D$ yields the desired sequence from $\mathcal K$ to $\mathcal K'$ with $T\leq3\cdot3^{d-2}=3^{d-1}$. Together with $W$ and the $2(d-2)$ classes added to form $\mathcal C$ and $\mathcal D$, the total number of new classes introduced is at most $1+2(d-2)+3k(3^{d-2}-1)\leq k(3^{d-1}-1)$, since $d\leq k$.
\end{proof}

Apply \cref{chain} to the families $\{A'_1,\ldots,A'_k\}$ and $\{B'_1,\ldots,B'_k\}$ with $\mathcal S=\emptyset$, obtaining a sequence $\mathcal K_0,\ldots,\mathcal K_T$ with $T\leq3^{k-1}$ and at most $k(3^{k-1}-1)$ new classes. We construct a sequence of classes from the collection in which every $k$ consecutive classes are distinct and pairwise complete. Start with the $k$-tuple $(A'_1,\ldots,A'_k)$. For $i=0,\ldots,T-1$, suppose that the last $k$ classes of the sequence form an ordering $(U_1,\ldots,U_k)$ of $\mathcal K_i$, and that $\mathcal K_{i+1}$ is obtained from $\mathcal K_i$ by replacing $U_p$ with $W$ for some $p\in[k]$. Append $U_1,\ldots,U_{p-1},W$ to the sequence. Each appended $U_j$ is immediately preceded by the other $k-1$ classes of $\mathcal K_i$, and $W$ is immediately preceded by the $k-1$ classes of $\mathcal K_i\cap\mathcal K_{i+1}$. Hence every $k$ consecutive classes remain distinct and pairwise complete, the new last $k$ classes form an ordering of $\mathcal K_{i+1}$, and $p\leq k$ classes are appended. After all $T$ steps, the sequence begins with $(A'_1,\ldots,A'_k)$ and ends with $B'_1,\ldots,B'_k$ in some order.

To reorder the last $k$ classes into $(B'_1,\ldots,B'_k)$, apply \cref{extension} once more to find a class $W^*$ complete to all $B'_j$. It suffices to show how to swap any two classes $U_i$ and $U_j$ with $i\neq j$ in the current last $k$-tuple $\mathcal U_0=(U_1,\ldots,U_k)$ by appending $3k$ classes. Define three $k$-tuples $\mathcal U_1,\mathcal U_2,\mathcal U_3$ successively: form $\mathcal U_1$ from $\mathcal U_0$ by replacing $U_i$ with $W^*$, form $\mathcal U_2$ from $\mathcal U_1$ by replacing $U_j$ with $U_i$, and form $\mathcal U_3$ from $\mathcal U_2$ by replacing $W^*$ with $U_j$. Append the classes of $\mathcal U_1,\mathcal U_2,\mathcal U_3$ in order, so that $\mathcal U_3$ is obtained from $\mathcal U_0$ by swapping $U_i$ and $U_j$. Each of $\mathcal U_0,\mathcal U_1,\mathcal U_2,\mathcal U_3$ consists of $k$ distinct classes, and any class appearing in two consecutive tuples occurs in the same position, so no class appears twice among any $k$ consecutive classes. Since $B'_1,\ldots,B'_k,W^*$ are pairwise complete, the required property is preserved. Moreover, $W^*$ does not appear in $\mathcal U_3$, so the same class $W^*$ can be used in subsequent swaps. At most $k-1$ swaps produce the final $k$-tuple $(B'_1,\ldots,B'_k)$, appending at most $3k(k-1)$ classes in total.

The constructed sequence has length $\ell_0\leq k+kT+3k(k-1)\leq L_0$ and ends with $(B'_1,\ldots,B'_k)$. Given an integer $L\leq\ell<L+k$, we have $\ell-\ell_0\geq L-L_0=k(k-1)$. Write $\ell-\ell_0=sk+t$ for integers $s$ and $t$ with $0\leq t\leq k-1$. Since $\ell-\ell_0\geq k(k-1)$, we have $s\geq k-1\geq t$, so $\ell-\ell_0=(s-t)k+t(k+1)$. Append $s-t$ copies of $(B'_1,\ldots,B'_k)$ and $t$ copies of $(W^*,B'_1,\ldots,B'_k)$ to the sequence. Because $B'_1,\ldots,B'_k,W^*$ are pairwise complete, every $k$ consecutive classes remain distinct and pairwise complete, the sequence still ends with $(B'_1,\ldots,B'_k)$, and its length is now $\ell<L+k$. As at most $k(3^{k-1}-1)+1\leq L_0$ applications of \cref{extension} were made, every class in the collection has size at least $M_{L_0}=(L+k)m$ and occurs at most $\ell<L+k$ times in the sequence. Replacing each occurrence by an $m$-subset of that class such that subsets chosen from the same class are pairwise disjoint yields the desired $m$-balanced $P_\ell^{k-1}$-blow-up.
\end{proof}

\section{Proof of Theorem~\ref{main}}\label{sec:assembly}

We now combine \cref{covering,connector} to prove \cref{main}, adapting the connecting and balancing argument of Lang and Sanhueza-Matamala~\cite{LSM}.
\begin{proof}[Proof of \cref{main}]
Let $k=r+1$. We may assume $0<\eta<1/2$. Let $c_0>0$ be given by \cref{covering}, and let $b>0$ and $L=L(k)$ be given by \cref{connector} with $\eps/2$ and $c_0/4$ in place of $\eps$ and $a$. Choose constants $c>0$ and $M>0$ with
\[
 1/n\ll c\ll 1/M\ll b,c_0,\eps,\eta,1/k.
\]
Let $G$ be an $n$-vertex graph with $\delta(G)\geq(1-1/k+\eps)n$, and let $\ell\in[n/(c\log n),n/M]$ be an integer. Set $m=\floor{n/\ell}$ and $s=\floor{c_0\log n/m}$. Since $M\leq n/\ell\leq c\log n$, we have $s\geq\floor{c_0/c}$ and $(c_0/2)\log n\leq sm\leq c_0\log n$.

\medskip
\noindent\textbf{Step 1: Covering the graph.}
Applying \cref{covering} with $sm$ in place of $m$, we obtain a partition of $V(G)$ into $K_k$-blow-ups $\mathcal V_i=(V_{i,1},\ldots,V_{i,k})$ for $i\in[t]$, where $|V_{i,j}|\in\{sm,sm+1\}$ for each $i\in[t]$ and $j\in[k]$, and all but fewer than $n^{1/2}$ of them are $sm$-balanced, while each remaining blow-up has precisely one cluster of size $sm+1$. Thus $tksm\leq n<tksm+n^{1/2}$. Let $\mathcal V$ be the family of all clusters of these blow-ups. Note that $t\leq n/(ksm)$ and $t\geq n/(2ksm)>n^{1/2}$, so in particular $t\geq2$.

\medskip
\noindent\textbf{Step 2: Connecting the blow-ups.}
Choose $d\in\{0,\ldots,k-1\}$ such that $tL+d\equiv\ell\pmod k$. We construct pairwise vertex-disjoint $m$-balanced connecting blow-ups $Q_1,\ldots,Q_t$, where $Q_i$ is a $P_L^{k-1}$-blow-up for $1\leq i\leq t-1$ and $Q_t$ is a $P_{L+d}^{k-1}$-blow-up, such that for each $i\in[t]$ the first $k$ clusters of $Q_i$ lie in $V_{i,1},\ldots,V_{i,k}$ in this order and its last $k$ clusters lie in $V_{i+1,1},\ldots,V_{i+1,k}$ in this order, with indices taken modulo $t$. Moreover, every cluster $V\in\mathcal V$ contains at most $\eta sm/8$ vertices of these blow-ups in total.

To do this, we build $Q_1,\ldots,Q_t$ sequentially. Suppose that $Q_1,\ldots,Q_{i-1}$ have been constructed for some $i\in[t]$ so that $K=\bigcup_{h<i}V(Q_h)$ satisfies $|V\cap K|\leq\eta sm/8$ for every $V\in\mathcal V$. Call a cluster $V\in\mathcal V$ \textbf{saturated} if $|V\cap K|\geq\eta sm/16$, and let $X$ be the union of all saturated clusters. Let $H_i$ be obtained from $G$ by deleting $K$ and all saturated clusters except those of $\mathcal V_i$ and $\mathcal V_{i+1}$. Since $|K|\leq tm(L+k)$ and $|X|\leq 16(sm+1)|K|/(\eta sm)$, we have
\[
 |K\cup X|\leq (1+32/\eta)tm(L+k)
 \leq\frac{(1+32/\eta)(L+k)}{ks}n\leq\frac{\eps n}{2}.
\]
Thus $|V(H_i)|\geq n/2$ and $\delta(H_i)\geq\delta(G)-\eps n/2\geq(1-1/k+\eps/2)|V(H_i)|$. Since $t\geq2$, the blow-ups $\mathcal V_i$ and $\mathcal V_{i+1}$ are vertex-disjoint. The sets $V_{i,j}\setminus K$ and $V_{i+1,j}\setminus K$ for $j\in[k]$ lie in $H_i$, and each has size at least $(1-\eta/8)sm\geq\floor{(c_0/4)\log|V(H_i)|}$, as $sm\geq(c_0/2)\log n$. Moreover, $m\leq c\log n\leq b\log|V(H_i)|$, so applying \cref{connector} to $H_i$ with $\eps/2$ and $c_0/4$ yields the required $Q_i$ of length $L$ if $i<t$ and of length $L+d$ if $i=t$. Because $H_i$ avoids $K$, the blow-up $Q_i$ is vertex-disjoint from $Q_1,\ldots,Q_{i-1}$.

It remains to verify that after adding $Q_i$, at most $\eta sm/8$ vertices have been used in every cluster $V\in\mathcal V$. Each $Q_h$ uses at most $m(L+k)$ vertices of $V$. When $V$ first becomes saturated, at most $\eta sm/16+m(L+k)$ of its vertices have been used. Thereafter $V$ is excluded from every subsequent $H_h$ unless it is a cluster of $\mathcal V_h$ or $\mathcal V_{h+1}$, which occurs for at most two values of $h$. Hence at most $\eta sm/16+3m(L+k)=(\eta/16+3(L+k)/s)sm\leq\eta sm/8$ vertices of $V$ are used in total.

\medskip
\noindent\textbf{Step 3: Balancing the blocks and closing the cycle.}
If every cluster of each $\mathcal V_i$ were split into $s$ blocks, then joining the resulting blow-ups with $Q_1,\ldots,Q_t$ would yield $\ell_0=tks+t(L-2k)+d$ blocks in total. Note that $\ell_0\equiv tL+d\equiv\ell\pmod k$. To obtain exactly $\ell$ blocks, we reduce the number of blocks per cluster in each $\mathcal V_i$ from $s$ to an integer $s_i$.

Since $m\leq n/\ell$ and $n<tksm+n^{1/2}$, we have $\ell\leq n/m<tks+n^{1/2}/m$. As $n^{1/2}<t$, $m\geq1$, and $L\geq2k+1$, it follows that $\ell_0-\ell>t(L-2k)-n^{1/2}/m>0$. On the other hand, $n/\ell<m+1$ and $n\geq tksm$ give $\ell>tksm/(m+1)=tks-tks/(m+1)$, so
\[
 0<\frac{\ell_0-\ell}{kt}<\frac{s}{m+1}+\frac{L-2k}{k}+\frac{d}{kt}\leq\frac{s}{M}+\frac{L}{k}\leq\frac{\eta s}{16}.
\]
Since $k\mid(\ell_0-\ell)$, we can choose integers $s_1,\ldots,s_t$ differing by at most one such that $\sum_{i=1}^t(s-s_i)=(\ell_0-\ell)/k$. Then $0\leq s-s_i\leq(\ell_0-\ell)/(kt)+1\leq\eta s/8$ for each $i\in[t]$, so $(1-\eta/8)s\leq s_i\leq s$ and $s_i\geq6$.

Let $Z=\bigcup_{i=1}^t V(Q_i)$. For each $i\in[t]$ and $j\in[k]$, let $B^{(1)}_{i,j}\subseteq V_{i,j}$ be the $j$th cluster among the last $k$ clusters of $Q_{i-1}$, and let $B^{(s_i)}_{i,j}\subseteq V_{i,j}$ be the $j$th cluster among the first $k$ clusters of $Q_i$. Partition $V_{i,j}\setminus Z$ into $s_i-2$ blocks $B^{(2)}_{i,j},\ldots,B^{(s_i-1)}_{i,j}$ whose sizes differ by at most one. Since $(1-\eta/8)sm\leq|V_{i,j}\setminus Z|\leq sm+1$ and $(1-\eta/4)s\leq s_i-2\leq s$, every $B^{(h)}_{i,j}$ with $2\leq h\leq s_i-1$ satisfies
\[
 (1-\eta/8)m-1
 \leq |B^{(h)}_{i,j}|
 \leq \frac{sm+1}{(1-\eta/4)s}+1
 \leq (1+\eta/2)m+2.
\]
Since $m=\floor{n/\ell}$ and $n/\ell\geq M$, every block $B^{(h)}_{i,j}$ and every cluster of $Q_1,\ldots,Q_t$ has size in $(1\pm\eta)n/\ell$.

For each $i\in[t]$, arrange the blocks of $\mathcal V_i$ in the order
\begin{equation}\label{winding}
B_{i,1}^{(1)},\ldots,B_{i,k}^{(1)},\;
B_{i,1}^{(2)},\ldots,B_{i,k}^{(2)},\;\ldots,\;
B_{i,1}^{(s_i)},\ldots,B_{i,k}^{(s_i)}.
\end{equation}
For each $j\in[k]$, the blocks $B^{(1)}_{i,j},\ldots,B^{(s_i)}_{i,j}$ are pairwise disjoint subsets of $V_{i,j}$, and any two blocks at distance at most $k-1$ in \eqref{winding} belong to distinct clusters of $\mathcal V_i$ and are therefore complete to each other. Hence \eqref{winding} forms a $P_{s_ik}^{k-1}$-blow-up $T_i$. By construction, its first $k$ blocks are the last $k$ clusters of $Q_{i-1}$, and its last $k$ blocks are the first $k$ clusters of $Q_i$.

Join $T_1,Q_1,T_2,Q_2,\ldots,T_t,Q_t$ cyclically along their common ordered $k$-tuples, counting each common block only once. See \cref{figure} for the case $r=2$, where $B_i^{(h)}=(B^{(h)}_{i,1},\ldots,B^{(h)}_{i,k})$.

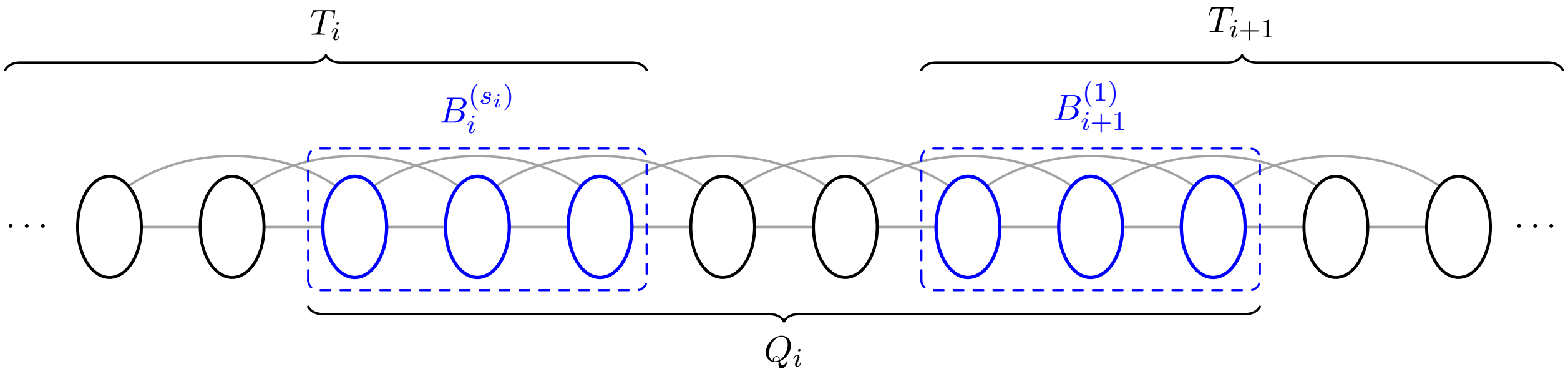
\begin{figure}[htbp]
\centering
\begin{tikzpicture}[
  x=1.30cm, y=1.34cm, line cap=round, line join=round, font=\normalsize,
  edgehint/.style={draw=black!36, line width=0.7pt},
  block/.style={draw=black, fill=white, line width=0.9pt},
  shared/.style={draw=blue, fill=white, line width=1.0pt},
  sharedbox/.style={draw=blue, dashed, rounded corners=3pt, line width=0.65pt},
  upperbrace/.style={decorate, decoration={brace, amplitude=4.5pt}, line width=0.7pt},
  lowerbrace/.style={decorate, decoration={brace, amplitude=4.5pt, mirror}, line width=0.7pt}
]
\foreach \j in {0,...,10}
  \draw[edgehint] (\j,0) -- ({\j+1},0);
\foreach \j in {0,...,9}
  \draw[edgehint] (\j,0.20) .. controls ({\j+0.5},0.68) and
    ({\j+1.5},0.68) .. ({\j+2},0.20);
\draw[sharedbox] (1.62,-0.50) rectangle (4.38,0.62);
\draw[sharedbox] (6.62,-0.50) rectangle (9.38,0.62);
\node[text=blue, above=3pt, inner sep=1.5pt] at (3,0.62) {$B_i^{(s_i)}$};
\node[text=blue, above=3pt, inner sep=1.5pt] at (8,0.62) {$B_{i+1}^{(1)}$};
\foreach \j in {0,1,5,6,10,11}
  \draw[block] (\j,0) ellipse (0.26 and 0.40);
\foreach \j in {2,3,4,7,8,9}
  \draw[shared] (\j,0) ellipse (0.26 and 0.40);
\node at (-0.65,0) {$\cdots$};
\node at (11.65,0) {$\cdots$};
\draw[upperbrace] (-0.85,1.24) -- (4.38,1.24) node[midway,above=5pt] {$T_i$};
\draw[upperbrace] (6.62,1.24) -- (11.85,1.24) node[midway,above=5pt] {$T_{i+1}$};
\draw[lowerbrace] (1.62,-0.63) -- (9.38,-0.63) node[midway,below=5pt] {$Q_i$};
\end{tikzpicture}
\caption{Joining $T_i$ and $T_{i+1}$ via $Q_i$ for $r=2$, with shared ordered triples $B_i^{(s_i)}$ and $B_{i+1}^{(1)}$; gray edges denote complete pairs.}
\label{figure}
\end{figure}

The first and last $k$ blocks of each $T_i$ are disjoint since $s_i\geq6$, and the same holds for each $Q_i$ since $\mathcal V_i$ and $\mathcal V_{i+1}$ are vertex-disjoint. In particular, the cyclic sequence has at least $2tk\geq4k$ blocks. Since each shared $k$-tuple has length $k$, no $k$ consecutive blocks can contain blocks on both sides of a shared $k$-tuple. Hence every $k$ consecutive blocks lie in a single blow-up $T_i$ or $Q_i$, and every pair of blocks at cyclic distance at most $k-1$ is complete.

Because $Q_1,\ldots,Q_t$ are pairwise vertex-disjoint, every vertex of $Z$ lies in a unique cluster of $Q_1,\ldots,Q_t$, while every vertex outside $Z$ lies in a unique block $B^{(h)}_{i,j}$ with $2\leq h\leq s_i-1$. Since each common ordered $k$-tuple is counted only once and no other blocks are shared among $T_1,Q_1,\ldots,T_t,Q_t$, these sets are precisely the blocks of the cyclic sequence, each appearing once, and hence they partition $V(G)$. The total number of blocks is
\[
 \sum_{i=1}^t ks_i+t(L-2k)+d
 =k\left(ts-\frac{\ell_0-\ell}{k}\right)+t(L-2k)+d
 =\ell.
\]
As $k-1=r$ and every block has size in $(1\pm\eta)n/\ell$, this yields the desired spanning $C_\ell^r$-blow-up.
\end{proof}

\section{Concluding remarks}

The question of extending the Bandwidth Theorem to graphs whose maximum degree grows with the number of vertices was already raised by B\"{o}ttcher, Schacht, and Taraz~\cite{BST}, and was further discussed by Lang and Sanhueza-Matamala~\cite{LSM}. Recall that an $\ell$-vertex graph $F$ has \textbf{bandwidth} at most $b$ if there is an ordering $v_1,\ldots,v_\ell$ of $V(F)$ such that $|i-j|\leq b$ for every edge $v_iv_j\in E(F)$. We pose the following blow-up version of this problem.

\begin{question}\label{q:bandwidth}
Let $k\geq2$ and $\Delta\geq1$ be integers, and let $\eps,\eta>0$. Do there exist $\beta,c,M>0$ and $n_0$ such that every graph $G$ on $n\geq n_0$ vertices with $\delta(G)\geq(1-1/k+\eps)n$ has the following property: for every integer $\ell\in[n/(c\log n),n/M]$ and every $\ell$-vertex $k$-colorable graph $F$ with maximum degree at most $\Delta$ and bandwidth at most $\beta\ell$, the graph $G$ contains a vertex-spanning complete blow-up of $F$ in which every cluster has size in $(1\pm\eta)n/\ell$?
\end{question}

\medskip
\noindent \textbf{\large Declaration on the use of AI.} 
ChatGPT was used in exploratory discussions and in reviewing an earlier draft of this paper, which proved \cref{conj} by directly extending the approach of Lang and Sanhueza-Matamala~\cite{LSM}. In particular, it suggested a substantially simpler strategy based on clique blow-up covers and a more direct connecting argument. We adopted this simplified approach, independently rewrote and verified all statements and proofs in the present manuscript, and take full responsibility for its content.

\begingroup
\renewcommand{\bibfont}{\small}
\setlength{\bibsep}{2pt}

\endgroup


\begin{thebibliography}{99}
\setlength{\parsep}{0pt}
\setlength{\parskip}{0pt}
\bibitem{AlonYuster}
N. Alon and R. Yuster,
$H$-factors in dense graphs,
\emph{J. Combin. Theory Ser. B} \textbf{66} (1996), no.~2, 269--282.

\bibitem{BollobasErdos}
B. Bollob\'{a}s and P. Erd\H{o}s,
On the structure of edge graphs,
\emph{Bull. Lond. Math. Soc.} \textbf{5} (1973), 317--321.

\bibitem{BST}
J. B\"{o}ttcher, M. Schacht, and A. Taraz,
Proof of the bandwidth conjecture of Bollob\'{a}s and Koml\'{o}s,
\emph{Math. Ann.} \textbf{343} (2009), 175--205.

\bibitem{BTW}
J. B\"{o}ttcher, A. Taraz, and A. W\"{u}rfl,
Spanning embeddings of arrangeable graphs with sublinear bandwidth,
\emph{Random Structures Algorithms} \textbf{48} (2016), no.~2, 270--289.

\bibitem{CDK}
P. Ch\^{a}u, L. DeBiasio, and H. A. Kierstead,
P\'{o}sa's conjecture for graphs of order at least $2\times 10^8$,
\emph{Random Structures Algorithms} \textbf{39} (2011), no.~4, 507--525.

\bibitem{DFK}
L. DeBiasio, S. Faizullah, and I. Khan,
Ore-degree threshold for the square of a Hamiltonian cycle,
\emph{Discrete Math. Theor. Comput. Sci.} \textbf{17} (2015),
no.~1, 13--32.

\bibitem{Dirac}
G. A. Dirac,
Some theorems on abstract graphs,
\emph{Proc. Lond. Math. Soc.} (3) \textbf{2} (1952), 69--81.

\bibitem{ErdosStone}
P. Erd\H{o}s and A. H. Stone,
On the structure of linear graphs,
\emph{Bull. Amer. Math. Soc.} \textbf{52} (1946), 1087--1091.

\bibitem{FWZ}
J. Fox, Y. Wigderson, and Y. Zhou,
Finding blowups one vertex at a time,
\href{https://arxiv.org/abs/2605.23301}{arXiv:2605.23301}.

\bibitem{HS}
A. Hajnal and E. Szemer\'{e}di,
Proof of a conjecture of P.~Erd\H{o}s,
in \emph{Combinatorial Theory and its Applications, II},
Colloq. Math. Soc. J\'{a}nos Bolyai, vol.~4,
North-Holland, Amsterdam, 1970, pp.~601--623.

\bibitem{KSSsquare}
J. Koml\'{o}s, G. N. S\'{a}rk\"{o}zy, and E. Szemer\'{e}di,
On the square of a Hamiltonian cycle in dense graphs,
\emph{Random Structures Algorithms} \textbf{9} (1996), nos.~1--2, 193--211.

\bibitem{KSS}
J. Koml\'{o}s, G. N. S\'{a}rk\"{o}zy, and E. Szemer\'{e}di,
On the P\'{o}sa--Seymour conjecture,
\emph{J. Graph Theory} \textbf{29} (1998), no.~3, 167--176.

\bibitem{KSSexact}
J. Koml\'{o}s, G. N. S\'{a}rk\"{o}zy, and E. Szemer\'{e}di,
Proof of the Seymour conjecture for large graphs,
\emph{Ann. Comb.} \textbf{2} (1998), no.~1, 43--60.

\bibitem{LSMbandwidth}
R. Lang and N. Sanhueza-Matamala,
A hypergraph bandwidth theorem,
\href{https://arxiv.org/abs/2412.14891v2}{arXiv:2412.14891v2}.

\bibitem{LSM}
R. Lang and N. Sanhueza-Matamala,
Blowing up Dirac's theorem,
\emph{Bull. Lond. Math. Soc.} \textbf{58} (2026), no.~1, e70285.

\bibitem{LSS}
I. Levitt, G. N. S\'{a}rk\"{o}zy, and E. Szemer\'{e}di,
How to avoid using the Regularity Lemma: P\'{o}sa's conjecture revisited,
\emph{Discrete Math.} \textbf{310} (2010), no.~3, 630--641.

\bibitem{Nikiforov}
V. Nikiforov,
Graphs with many copies of a given subgraph,
\emph{Electron. J. Combin.} \textbf{15} (2008), no.~1, Note 6.

\end{thebibliography}
\end{document}